\documentclass{interact}
\usepackage{bm}
\def\<{\langle}
\def\>{\rangle}
\usepackage{upgreek}

\usepackage{amsmath, amsthm, amscd, amsfonts, amssymb, graphicx, color}
\usepackage[bookmarksnumbered, colorlinks, plainpages]{hyperref}
\hypersetup{colorlinks=true,linkcolor=red, anchorcolor=green, citecolor=red, urlcolor=red, filecolor=magenta, pdftoolbar=true}

\newtheorem{theorem}{Theorem}[section]
\newtheorem{lemma}[theorem]{Lemma}
\newtheorem{proposition}[theorem]{Proposition}
\newtheorem{corollary}[theorem]{Corollary}
\theoremstyle{definition}

\newtheorem{example}[theorem]{Example}
\newtheorem{remark}[theorem]{Remark}

\theoremstyle{definition}

\newcommand{\E}{{E}}
\newcommand{\LE}{\mathcal{L}(\E)}
\newcommand{\KT}{\mathcal{K}_\Theta}
\newcommand{\TT}{\mathcal{T}(\mathcal{K}_\Theta)}
\newcommand{\MT}{\mathcal{M}_\Theta}
\newcommand{\Pt}{P_\Theta}
\newcommand{\Pz}{P_0}
\newcommand{\Pp}{P_\perp}
\newcommand{\D}{\mathbb{D}}
\newcommand{\T}{\mathbb{T}}
\newcommand{\C}{\mathbb{C}}
\def\dss{\displaystyle}
\theoremstyle{remark}

\numberwithin{equation}{section}

\begin{document}
	\title{ Products of Matrix Valued Truncated Toeplitz Operators and Their Symbols}
	
	\author{
	\name{Muhammad Ahsan Khan}
	\affil{Department of Mathematics, University of Kotli Azad Jammu $\&$ Kashmir, Kotli 11100, Azad Jammu $\&$ Kashmir, Pakistan, Email ahsankhan388@hotmail.com}
}
	
	\maketitle
	\begin{center}
		\small\textit{Dedicated to \textbf{Professor Dan Timotin} in appreciation of his guidance and contributions to my mathematical development.}
	\end{center}
	\vspace{0.3cm}
	\begin{abstract}
	Let $\Theta$ be a pure matrix valued inner function with $\Theta(0)=0$, acting on a finite dimensional space $\E$, and let $\KT=H^2(\E)\ominus\Theta H^2(\E)$ be the associated vector valued model space. We give a necessary and sufficient condition for the product of two matrix valued truncated Toeplitz operators (MTTOs) to be again an MTTO: the product $A_\Phi A_\Psi$ is an MTTO exactly when two explicit finite rank operators built from the symbols coincide.  We also determine the symbol (in a normalized form) of the product whenever it is an MTTO . We deduce Brown--Halmos type sufficient conditions, a rank inequality, a complete rank-one description of the scalar case, and the coefficient condition for block Toeplitz matrices.
	\end{abstract}
	
	
	\begin{amscode}
	47B35, 47B32, 30J05, 47A20.
	\end{amscode}	
	
	\section{Introduction}
	When is the product of two operatorsss taken from a given class again belongs to that class is one of the mainstream problems inn operator theory. It underlies the study of algebras of operators generated by a distinguished class, and it has a long history for Toeplitz operators on the Hardy space. The classical theorem of Brown and Halmos \cite{BH} gives a complete answer there: the product of two Toeplitz operators is again a Toeplitz operator exactly when either the first symbol is antianalytic or the second symbol is analytic, and in that case the symbol of the product is the product of the symbols.
	
	Truncated Truncated Toeplitz operators are compressions of multiplication operators to model spaces, that is, to the subspaces of the Hardy space that are invariant under the backward shift. They were formally introduced and systematically studied by Sarason \cite{Sar}, and a large body of work followed, surveyed in \cite{GR} and in the monograph \cite{GMR}. The questions of bounded symbols and of the reproducing kernel thesis were treated in \cite{BCFMT,BBK}, and commutation relations were studied in \cite{CT}. For truncated Toeplitz operators the product problem is much more delicate than for Toeplitz operators, because the compression destroys the multiplicative structure of symbols: it is well known that the product of two truncated Toeplitz operators is in general not a truncated Toeplitz operator. The scalar problem of deciding when it is was investigated by Sedlock \cite{Sed}.
	
	Matrix valued truncated Toeplitz operators act on model spaces of vector valued functions. They contain, as the simplest examples, the block Toeplitz matrices, and their basic properties, including a characterization through the defect of the compressed shift, were established by Khan and Timotin \cite{KT}. In view of the scalar results, there arises the basic question of when the product of two such operators is again of the same type. This question was taken up in a previous paper of the author \cite{K}. What was done there is a characterization which is valid only under supplementary assumptions: the symbols are required to belong to a commutative algebra of matrix functions that commute, in a doubly commuting sense, with the inner function, and the coefficient space is required to carry a conjugation compatible with the inner function. Outside this framework no description of the pairs whose product remains in the class was available.
	
	What we do in the current paper is to treat the problem without these supplementary assumptions. We prove a characterization: the product of two matrix valued truncated Toeplitz operators is again a matrix valued truncated Toeplitz operator exactly when an explicit equality between two finite rank operators holds. Each of the two operators is defined directly from the symbols, and no commutation relation or conjugation is involved. The proof rests on an identity which expresses the defect of a product through the defects of the factors, combined with the observation that the compression of the defect to the orthogonal complement of the constants is the only part that matters. Whenever the product is of the same type, we also determine its symbol: in a normalized form the symbol is unique, we give explicit formulas for it in terms of the symbols of the factors, and these formulas show that, in contrast with the classical theorem, it is in general not the product of the symbols but differs from it by correction terms produced by the interaction of the analytic part of one factor with the coanalytic part of the other. As a by-product we obtain that the failure of a product of two such operators to be of the same type is measured by an operator whose rank does not exceed the dimension of the coefficient space. We derive sufficient conditions of Brown and Halmos type, a rank inequality linking the two factors, a complete description of the scalar case in terms of rank one operators, and we recover the coefficient condition for block Toeplitz matrices. In the final part we present examples that are not block Toeplitz: they are built on a Blaschke product different from a power of the independent variable, and they exhibit genuinely new phenomena, among them products whose symbol is not the product of the symbols.
	
	The article is organized as follows. Section 2 fixes notation and recalls the earlier results that are needed, including the theorem of \cite{K} under supplementary assumptions. Section 3 contains the technical lemmas. Section 4 states and proves the main theorem and relates it to the earlier result. Section 5 determines the symbol of the product and collects consequences. Section 6 and secton 7 treats the scalar, the block Toeplitz cases and a Blaschke model space with matrix coefficients respectively with examples.

	\section{Preliminaries}
	
	Let $\C$ be the complex plane, $\D$ the open unit disc and $\T$ the unit circle. Let $\E$ be a Hilbert space of finite dimension $d$, identified with $\C^d$, and let $\LE$ be the algebra of $d\times d$ matrices. The spaces $L^2(\E)$, $H^2(\E)$, $L^2(\LE)$, $H^2(\LE)$, $H^\infty(\LE)$ are defined as usual, with the normalized Lebesgue measure on $\T$; the space $L^2(\LE)$ is identified with the matrices having entries in $L^2$. For an operator $A$, $A^*$ is its adjoint, and for a matrix function $\Phi$ we write $\Phi^*(z)=\Phi(z)^*$ on $\T$. The forward shift on $H^2(\E)$ is $(S_+f)(z)=zf(z)$.
	
	An \emph{inner} function is $\Theta\in H^\infty(\LE)$ whose boundary values are unitary a.e.; it is \emph{pure} if $\|\Theta(0)\|<1$. For a pure inner function $\Theta$, the \emph{model space} is
	\[
	\KT=H^2(\E)\ominus\Theta H^2(\E),
	\]
	with orthogonal projection $\Pt$. Recall that $\KT\cap H^\infty(\E)$ is dense in $\KT$. The analogous space of matrix functions is $\MT=H^2(\LE)\ominus\Theta H^2(\LE)$, i.e.\ the matrices whose columns lie in $\KT$. The \emph{model operator} is $S=S_\Theta\in\mathcal{L}(\KT)$, $Sf=\Pt(zf)$; its adjoint is $S^*f=(f-f(0))/z$.
	
	For $A\in\mathcal L(\KT)$ we put
	\[
	\Delta(A)=A-SAS^*.
	\]
	
	Throughout this paper we assume
	\[
	\Theta(0)=0,\qquad\text{so that}\qquad \Theta(z)=z\Theta_1(z),\quad \Theta_1\ \text{inner}.
	\]
	This is the setting in which the product problem was studied in \cite{K}. We recall from \cite[Section 2 and (4.1)]{K} (see also \cite{KT}) the following facts.
	
	\begin{lemma}\label{lem:model}
		Let $\Theta(0)=0$. Then:
		\begin{enumerate}
			\item the constant functions belong to $\KT$ and $\KT=\E\oplus z\,\mathcal K_{\Theta_1}$;
			\item $I-SS^*=\Pz$, the orthogonal projection onto the constants;
			\item $I-S^*S=P_{\mathcal D}$, the orthogonal projection onto $\mathcal D=\{\Theta_1x:\ x\in\E\}\subset\KT$.$\zeta$
		\end{enumerate}
	\end{lemma}
	
	We write $J_0:\E\to\KT$ for the embedding of the constants, so that $\Pz=J_0J_0^*$ and $J_0^*f=f(0)$, and $\Pp=I-\Pz$ for the projection onto $z\mathcal K_{\Theta_1}$. We denote by $V:\E\to\KT$ the isometry $Vx=\Theta_1x$; by Lemma~\ref{lem:model}(c), $P_{\mathcal D}=VV^*$. For $G\in\MT$ define $J_G:\E\to\KT$ by $J_Gx=Gx$. By Lemma 4.2 of \cite{K}, $G\mapsto J_G$ is a bijection between $\MT$ and $\mathcal L(\E,\KT)$.
	
	Let $\Phi\in L^2(\LE)$. The map $f\mapsto\Pt(\Phi f)$ is defined on $\KT\cap H^\infty(\E)$. If it is bounded, it extends to an operator $A_\Phi=A_\Phi^\Theta\in\mathcal L(\KT)$, called a \emph{matrix valued truncated Toeplitz operator} (MTTO), with \emph{symbol} $\Phi$ \cite{KT}. The set of all MTTOs on $\KT$ is denoted $\TT$. One has $A_\Phi^*=A_{\Phi^*}$, so $\TT$ is a self adjoint linear space, and $S_\Theta=A_{zI_\E}$. A bounded operator may have no bounded symbol, but by \cite{KT} every element of $\TT$ has a symbol in $\MT+\MT^*$; for this reason we consider only such symbols. Using $\KT=\E\oplus z\mathcal K_{\Theta_1}$, every symbol can be written in the form
	\begin{equation}\label{eq:symbol}
		\Phi=\Phi_0+z\Phi_++(z\Phi_-)^*,\qquad \Phi_0\in\LE,\ \ \Phi_\pm\in\mathcal M_{\Theta_1},
	\end{equation}
	(see Section 4 of \cite{K}). We use this form throughout. For such $\Phi$ we define two linear maps $\E\to\KT$:
	\[
	J_{z\Phi_+}x=z\Phi_+x,\qquad R_\Phi x=\Pt(\Phi\,\Theta x).
	\]
	Both have rank at most $d$. The map $R_\Phi$ is well defined for all $\Phi\in L^2(\LE)$ since $\Theta x$ is bounded.
	
	We recall only the results from \cite{KT, K} that are needed. The first is the characterization of MTTOs by Khan and Timotin \cite{KT}.
	
	\begin{theorem}\label{thm:KTchar}
		Let $\Theta(0)=0$. A bounded operator $A$ on $\KT$ belongs to $\TT$ if and only if there are operators $B,B'$ on $\KT$ such that
		\[
		\Delta(A)=B\Pz+\Pz B'.
		\]
		In this case $A=A_{\Phi+\Phi'^*}$ with $\Phi,\Phi'\in H^2(\LE)$.
	\end{theorem}
	
	The product problem was solved in \cite{K} under supplementary hypotheses:
	\begin{enumerate}
		\item[(H1)] $\Theta(0)=0$;
		\item [(H2)] there is a conjugation $\Gamma$ on $\E$ with $\Theta(e^{it})^*=\Gamma\Theta(e^{it})\Gamma$ a.e.;
		\item[(H3)] the symbols belong to a commutative algebra $\mathfrak F\subset\MT+\MT^*$ whose elements doubly commute with the values of $\Theta$.
	\end{enumerate}
	Under (H2), $C_\Gamma f=z\Theta_1\Gamma f$ is a conjugation on $z\mathcal K_{\Theta_1}$ (Lemma 2.1 of \cite{K}), and for $G\in\MT+\MT^*$ we write $J_{\mathbf C_\Gamma(G)}x=C_\Gamma(G\Gamma x)$.
	Under the above supplementary assumptions, the below result (Theorem 4.5 of \cite{K}) describe the necessary and sufficient condition for the product closeness of two MTTOs.  
	\begin{theorem}\label{thm:K45}
		Assume (H1)--(H3) and let $\Phi,\Psi\in\mathfrak F$. Then $A_\Phi A_\Psi\in\TT$ if and only if
		\[
		J_{z\Phi_+}J_{z\Psi_-}^*=J_{\mathbf C_\Gamma(z\Phi_-)}J_{\mathbf C_\Gamma(z\Psi_+)}^*.
		\]
	\end{theorem}
	
	Hypotheses (H2) and (H3) are restrictive: (H3) excludes pairs of symbols that do not commute, which is the typical situation for matrix valued symbols. The purpose of this article is to remove (H2) and (H3), keeping the normalization (H1).

	\section{Some Basic Results and the Product Identity}
	
	\begin{lemma}\label{lem:basic}
		Let $\Theta(0)=0$. Then:
		\begin{enumerate}
			\item[(a)] $\Pt M_z\Pt=\Pt M_z$ on $H^2(\E)$; consequently $S(\Pt g)=\Pt(zg)$ for every $g\in H^2(\E)$;
			\item[(b)] $\Pz S=0$ and $S^*\Pz=0$; hence $\Pp S=S$ and $S^*\Pp=S^*$;
			\item[(c)] $SV=0$, that is, $S(\Theta_1x)=0$ for $x\in\E$.
		\end{enumerate}
	\end{lemma}
	\begin{proof}
		(a) The subspace $\Theta H^2(\E)$ is invariant for $M_z$, so $\Pt M_z(I-\Pt)=0$, which is the first claim. Then $S\Pt g=\Pt(z\Pt g)=\Pt(zg)$.
		
		(b) For $g\in H^2(\E)$, $(\Pt g)(0)=g(0)-(\Theta\,P_+\Theta^*g)(0)=g(0)$ because $\Theta(0)=0$. With $g=zf$ we obtain $(Sf)(0)=0$, i.e.\ $\Pz S=0$. Taking adjoints gives $S^*\Pz=0$, and the rest follows from $\Pp=I-\Pz$.
		
		(c) $S(\Theta_1x)=\Pt(z\Theta_1x)=\Pt(\Theta x)=0$.
	\end{proof}
	The below result gives the another criteria for a bounded linear operator on $\KT$ be an MTTO. 
	\begin{lemma}\label{lem:member}
		Let $\Theta(0)=0$. A bounded operator $A$ on $\KT$ belongs to $\TT$ if and only if
		\[
		\Pp\,\Delta(A)\,\Pp=0 .
		\]
	\end{lemma}
	\begin{proof}
		By Theorem~\ref{thm:KTchar}, $A\in\TT$ iff $\Delta(A)=B\Pz+\Pz B'$ for some $B,B'$. Since $\Pz\Pp=\Pp\Pz=0$, such an operator satisfies $\Pp\Delta(A)\Pp=0$. Conversely, if $\Pp\Delta(A)\Pp=0$, then
		\[
		\Delta(A)=\Pz\Delta(A)+\Pp\Delta(A)\Pz=(\Pp\Delta(A))\Pz+\Pz(\Delta(A)),
		\]
		which has the required form with $B=\Pp\Delta(A)$ and $B'=\Delta(A)$.
	\end{proof}
	
	\begin{lemma}\label{lem:prod}
		For all bounded operators $A,B$ on $\KT$ (with $\Theta(0)=0$),
		\[
		\Delta(AB)=A\,\Delta(B)+\Delta(A)\,SBS^*-S A\,VV^*B\,S^* .
		\]
	\end{lemma}
	\begin{proof}
		Using Lemma~\ref{lem:model}(c),
		\[
		A\Delta(B)+\Delta(A)SBS^*=AB-ASBS^*+ASBS^*-SAS^*SBS^*=AB-SA(I-VV^*)BS^*.
		\]
		Hence $A\Delta(B)+\Delta(A)SBS^*=\Delta(AB)+SAVV^*BS^*$, which is what we wanted.
	\end{proof}
	
	\begin{lemma}\label{lem:data}
		Let $\Theta(0)=0$ and let $\Phi$ be as in \eqref{eq:symbol}. Then
		\begin{enumerate}
			\item[(i)] $\Delta(A_\Phi)=J_{\Phi_0+z\Phi_+}J_0^*+J_0J_{z\Phi_-}^*$;
			\item[(ii)] $\Pp A_\Phi J_0=J_{z\Phi_+}$;
			\item[(iii)] $S A_\Phi V=R_\Phi$.
		\end{enumerate}
	\end{lemma}
	\begin{proof}
		(i) Let $G\in\MT$ be analytic. For $f\in\KT\cap H^\infty(\E)$ we have $S^*f=(f-f(0))/z\in\KT\cap H^\infty(\E)$, so by Lemma~\ref{lem:basic}(a),
		\[
		SA_GS^*f=S\Pt\!\Big(G\,\tfrac{f-f(0)}{z}\Big)=\Pt\big(G(f-f(0))\big)=A_Gf-\Pt(Gf(0)).
		\]
		Hence $\Delta(A_G)f=\Pt(Gf(0))=Gf(0)=J_GJ_0^*f$, since the columns of $G$ lie in $\KT$. Apply this to $G=\Phi_0+z\Phi_+\in\MT$. For the remaining part of \eqref{eq:symbol}, $A_{(z\Phi_-)^*}=A_{z\Phi_-}^*$ and $\Delta(A^*)=\Delta(A)^*$, so $\Delta(A_{(z\Phi_-)^*})=(J_{z\Phi_-}J_0^*)^*=J_0J_{z\Phi_-}^*$.
		
		(ii) For $x\in\E$: $\Pt(\Phi_0x)=\Phi_0x$ is constant; $\Pt(z\Phi_+x)=z\Phi_+x$ because $z\Phi_+x\in z\mathcal K_{\Theta_1}\subset\KT$; and $\bar z\Phi_-^*x$ has only negative Fourier coefficients, so $\Pt(\bar z\Phi_-^*x)=0$. Hence $A_\Phi x=\Phi_0x+z\Phi_+x$, and $\Pp$ removes the constant term.
		
		(iii) By Lemma~\ref{lem:basic}(a), $SA_\Phi Vx=S\Pt(\Phi\Theta_1x)=\Pt(z\Phi\Theta_1x)=\Pt(\Phi\Theta x)$, because $z$ is a scalar and $z\Theta_1=\Theta$.
	\end{proof}
	
	\begin{remark}
		Statement (iii) is the point where the argument departs from \cite{K}: there the corresponding computation of $SA_{\hat\Phi}V$ used the commutation of $\Phi$ with $\Theta$ and the conjugation $C_\Gamma$ to obtain $J_{\mathbf C_\Gamma(z\Phi_-)}$. The identity in (iii) requires neither.
	\end{remark}

	\section{The Product of MTTOs}
	
	\begin{theorem}\label{thm:main}
		Let $\Theta(0)=0$, and let $\Phi,\Psi$ be symbols of MTTOs written in the form \eqref{eq:symbol}. Then
		\[
		\Pp\,\Delta(A_\Phi A_\Psi)\,\Pp=N(\Phi,\Psi):=J_{z\Phi_+}J_{z\Psi_-}^*-R_\Phi R_{\Psi^*}^* .
		\]
		Consequently
		\begin{equation}\label{eq:star}
			A_\Phi A_\Psi\in\TT\quad\Longleftrightarrow\quad J_{z\Phi_+}J_{z\Psi_-}^*=R_\Phi R_{\Psi^*}^* .\tag{$\star$}
		\end{equation}
		The operator $N(\Phi,\Psi)$ has rank at most $d=\dim\E$.
	\end{theorem}
	
	\begin{proof}
		Write $A=A_\Phi$ and $B=A_\Psi$. By Lemma~\ref{lem:prod},
		\[
		\Pp\Delta(AB)\Pp=\Pp A\Delta(B)\Pp+\Pp\Delta(A)SBS^*\Pp-\Pp SAVV^*BS^*\Pp .
		\]
		We treat the three terms separately.
		
		 By Lemma~\ref{lem:basic}(b), $\Pp S=S$ and $S^*\Pp=S^*$, so the third term equals
		$
		(SAV)(V^*BS^*)=(SAV)(SB^*V)^* .
		$
		Now $B^*=A_{\Psi^*}$, so Lemma~\ref{lem:data}(iii), applied to $A_\Phi$ and to $A_{\Psi^*}$, gives $R_\Phi R_{\Psi^*}^*$.
		
		Since $S=\Pp S$, the second term can be expressed as 
		$
		\Pp\Delta(A)SBS^*\Pp=\big(\Pp\Delta(A)\Pp\big)\,SBS^*\Pp=0
		$
		by Lemma~\ref{lem:member}, because $A\in\TT$.
		
		Since $\Pp\Delta(B)\Pp=0$ we have $\Delta(B)\Pp=\Pz\Delta(B)\Pp$, hence $\Pp A\Delta(B)\Pp=\Pp A\Pz\Delta(B)\Pp$. By Lemma~\ref{lem:data}(i), \[
		\Pz\Delta(B)\Pp=J_0J_{z\Psi_-}^* .
		\]
		Indeed, $\Pz\,J_{\Psi_0+z\Psi_+}J_0^*\Pp=0$ since $J_0^*\Pp=0$, while $\Pz J_0=J_0$ and $J_{z\Psi_-}^*\Pp=J_{z\Psi_-}^*$ because $\operatorname{ran}J_{z\Psi_-}\subset\operatorname{ran}\Pp$. Therefore, by Lemma~\ref{lem:data}(ii), the first term has the form
		$
		\Pp A\Pz\Delta(B)\Pp=\Pp A J_0J_{z\Psi_-}^*=J_{z\Phi_+}J_{z\Psi_-}^* .
		$
		
		Adding the three terms gives the formula for $N(\Phi,\Psi)$. The equivalence \eqref{eq:star} is Lemma~\ref{lem:member}, and the rank bound holds since both summands factor through $\E$.
	\end{proof}
	We define $W_\Phi,Z_\Psi:\E\oplus\E\to\KT$ by
	\[
	W_\Phi(x,y)=J_{z\Phi_+}x+R_\Phi y,\qquad Z_\Psi(x,y)=J_{z\Psi_-}x-R_{\Psi^*}y .
	\]
	Then $N(\Phi,\Psi)=W_\Phi Z_\Psi^*$, where $Z_\Psi^*f=(J_{z\Psi_-}^*f,\,-R_{\Psi^*}^*f)$.
	
	\begin{corollary}\label{cor:subspace}
		$A_\Phi A_\Psi\in\TT$ if and only if $\operatorname{ran}Z_\Psi^*\subset\ker W_\Phi$ in $\E\oplus\E$. In particular, if $A_\Phi A_\Psi\in\TT$ then
		\[
		\operatorname{rank}W_\Phi+\operatorname{rank}Z_\Psi\le 2d,
		\]
		and if $W_\Phi$ is injective then $A_\Phi A_\Psi\in\TT$ if and only if $J_{z\Psi_-}=0$ and $R_{\Psi^*}=0$.
	\end{corollary}
	\begin{proof}
		$N=W_\Phi Z_\Psi^*=0$ means $\operatorname{ran}Z_\Psi^*\subset\ker W_\Phi$. Then $\operatorname{rank}Z_\Psi=\dim\operatorname{ran}Z_\Psi^*\le\dim\ker W_\Phi=2d-\operatorname{rank}W_\Phi$. If $W_\Phi$ is injective then $Z_\Psi^*=0$, so $Z_\Psi=0$, i.e.\ $J_{z\Psi_-}x=R_{\Psi^*}y$ for all $x,y$, which forces both maps to vanish.
	\end{proof}
	
The below result decscribes the relation with earlier proved result of \cite{K} concerning the product of MTTOs.
	
	\begin{proposition}\label{prop:recover}
		Assume (H1)--(H3) and $\Phi,\Psi\in\mathfrak F$. Then $R_\Phi=J_{\mathbf C_\Gamma(z\Phi_-)}$ and $R_{\Psi^*}=J_{\mathbf C_\Gamma(z\Psi_+)}$. Consequently Theorem~\ref{thm:main} contains Theorem~\ref{thm:K45}.
	\end{proposition}
	\begin{proof}
		Write $\Phi=\hat\Phi+\Phi_0$. Since $\Phi_0$ commutes with $\Theta$ by (H3), $A_{\Phi_0}S=SA_{\Phi_0}$ by the Sz.-Nagy--Foias commutation theorem \cite[Chapter VI]{SNF}, \cite[Proposition 3.1]{K}, so $SA_{\Phi_0}V=A_{\Phi_0}SV=0$ by Lemma~\ref{lem:basic}(c). For $\hat\Phi$, the computation in the proof of Lemma 4.3 of {K}, which uses (H2) and (H3), gives $SA_{\hat\Phi}V=J_{\mathbf C_\Gamma(z\Phi_-)}$, and likewise for $\Psi^*$. Together with Lemma~\ref{lem:data}(iii) this proves what we needed.
	\end{proof}
	
	Thus the quantity that appears in \cite{K} through a conjugation is, in general, the operator $R_\Phi=SA_\Phi V$.
	
	\section{The Symbol of the Product of MTTOs}\label{sec:symbol}
	
	When \eqref{eq:star} holds, $A_\Phi A_\Psi$ is an MTTO and one may ask for its symbol. In the classical Brown--Halmos theorem the symbol of the product is the product of the symbols. We show that for MTTOs this is no longer so, and we compute the symbol exactly. Throughout, $\Theta(0)=0$ and all symbols are written in the normalized form \eqref{eq:symbol}; for $k\ge0$ let $\Phi_\pm(k),\Psi_\pm(k)\in\LE$ denote the Taylor coefficients of $\Phi_\pm,\Psi_\pm\in\mathcal M_{\Theta_1}\subset H^2(\LE)$.
	
	\begin{lemma}\label{lem:unique}
		Let $\Phi$ be as in \eqref{eq:symbol}. Then
		\[
		A_\Phi J_0=J_{\Phi_0+z\Phi_+},\qquad A_\Phi^*J_0=J_{\Phi_0^*+z\Phi_-}.
		\]
		Consequently $\Phi_0=J_0^*A_\Phi J_0$, $J_{z\Phi_+}=\Pp A_\Phi J_0$ and $J_{z\Phi_-}=\Pp A_\Phi^*J_0$. In particular, if $A_\Phi=A_\Omega$ with $\Phi,\Omega$ both of the form \eqref{eq:symbol}, then $\Phi=\Omega$.
	\end{lemma}
	\begin{proof}
		The first identity is Lemma~\ref{lem:data}(ii) with the constant term kept: $A_\Phi x=\Phi_0x+z\Phi_+x$. Since $A_\Phi^*=A_{\Phi^*}$ and $\Phi^*=\Phi_0^*+z\Phi_-+(z\Phi_+)^*$ is again of the form \eqref{eq:symbol}, with $(\Phi^*)_+=\Phi_-$ and $(\Phi^*)_-=\Phi_+$, the second identity follows. If $A_\Phi=A_\Omega$, comparing the constant terms and then the remaining terms of $A_\Phi J_0x=A_\Omega J_0x$ gives $\Phi_0=\Omega_0$ and $\Phi_+=\Omega_+$, and the same for the adjoints gives $\Phi_-=\Omega_-$.
	\end{proof}
	
	\begin{theorem}\label{thm:symbol}
		Let $\Theta(0)=0$, let $\Phi,\Psi$ be symbols of MTTOs in the form \eqref{eq:symbol}, and assume $A_\Phi A_\Psi\in\TT$ (equivalently, \eqref{eq:star} holds). Then $A_\Phi A_\Psi=A_\Omega$, where $\Omega=\Omega_0+z\Omega_++(z\Omega_-)^*$ is the unique normalized symbol, given by
		\begin{enumerate}
			\item $\displaystyle \Omega_0=\Phi_0\Psi_0+\sum_{k\ge0}\Phi_-(k)^*\Psi_+(k)=\Phi_0\Psi_0+\int_{\T}\Phi_-^*\Psi_+\,dm$;
			\item $\displaystyle z\Omega_+x=\Pp A_\Phi\big(\Psi_0x+z\Psi_+x\big)$ for $x\in\E$;
			\item $\displaystyle z\Omega_-x=\Pp A_{\Psi^*}\big(\Phi_0^*x+z\Phi_-x\big)$ for $x\in\E$.
		\end{enumerate}
		Equivalently, $\Omega_0=J_0^*A_\Phi A_\Psi J_0$, $J_{z\Omega_+}=\Pp A_\Phi A_\Psi J_0$ and $J_{z\Omega_-}=\Pp(A_\Phi A_\Psi)^*J_0$.
	\end{theorem}
	\begin{proof}
		Since $A_\Phi A_\Psi\in\TT$, it has a symbol in the form \eqref{eq:symbol} by Theorem~\ref{thm:KTchar}; by Lemma~\ref{lem:unique} it is unique and its data are read off from $A_\Phi A_\Psi$ as stated in the last sentence of the theorem. By the same lemma, $A_\Psi J_0x=\Psi_0x+z\Psi_+x$, so
		\[
		A_\Phi A_\Psi J_0x=A_\Phi(\Psi_0x+z\Psi_+x).
		\]
		Applying $\Pp$ gives (b), and $J_0^*$ gives the formula $\Omega_0x=(A_\Phi(\Psi_0x+z\Psi_+x))(0)$.
		
		To evaluate it, let $f\in\KT\cap H^\infty(\E)$ with Taylor coefficients $f_n\in\E$. By the computation in the proof of Lemma~\ref{lem:basic}(b), $(\Pt h)(0)=h(0)$ for $h\in H^2(\E)$, hence $(A_\Phi f)(0)$ is the constant Fourier coefficient of $\Phi f$, namely $\sum_{n\ge0}\Phi(-n)f_n$, where $\Phi(m)$ are the Fourier coefficients of $\Phi$. From \eqref{eq:symbol}, $\Phi(0)=\Phi_0$ and $\Phi(-n)=\Phi_-(n-1)^*$ for $n\ge1$. Both sides depend continuously on $f\in\KT$ (the series is controlled by $\|\Phi_-\|_{H^2}\|f\|$ and the left side by the boundedness of $A_\Phi$), so
		\[
		(A_\Phi g)(0)=\Phi_0g_0+\sum_{n\ge1}\Phi_-(n-1)^*g_n\qquad(g\in\KT).
		\]
		For $g=\Psi_0x+z\Psi_+x$ we have $g_0=\Psi_0x$ and $g_n=\Psi_+(n-1)x$ for $n\ge1$, which gives (a); the integral form is Parseval's identity.
		
		For (c), $(A_\Phi A_\Psi)^*=A_{\Psi^*}A_{\Phi^*}$ is the product of the MTTOs with the normalized symbols $\Psi^*$ and $\Phi^*$, for which $(\Psi^*)_0=\Psi_0^*$, $(\Psi^*)_\pm=\Psi_\mp$, and the same for $\Phi^*$. Its normalized symbol is $\Omega^*$, with $(\Omega^*)_+=\Omega_-$. Applying (b) to the pair $(\Psi^*,\Phi^*)$ gives $z\Omega_-x=\Pp A_{\Psi^*}(\Phi_0^*x+z\Phi_-x)$.
	\end{proof}
	
	\begin{remark}\label{rem:cross}
		Since $A_\Phi y=\Phi_0y+z\Phi_+y$ for a constant $y$, we have $\Pp A_\Phi(\Psi_0x)=z\Phi_+\Psi_0x$, and therefore
		\[
		z\Omega_+x=z\Phi_+\Psi_0x+\Pp A_\Phi(z\Psi_+x),\qquad
		z\Omega_-x=z\Psi_-\Phi_0^*x+\Pp A_{\Psi^*}(z\Phi_-x).
		\]
		The terms $\Pp A_\Phi(z\Psi_+x)$ and $\Pp A_{\Psi^*}(z\Phi_-x)$, as well as the series in (a), contain the interaction between the coanalytic part of one factor and the analytic part of the other; they have no counterpart in the pointwise product of the symbols.
	\end{remark}
	
	\begin{corollary}\label{cor:symbolprod}
		Let $\Theta(0)=0$, let $\Phi=\Phi_0+z\Phi_+$ and $\Psi=\Psi_0+(z\Psi_-)^*$ (that is, $\Phi_-=0$ and $\Psi_+=0$), and assume $A_\Phi A_\Psi\in\TT$. Then the normalized symbol of $A_\Phi A_\Psi$ is
		\[
		\Omega=\Phi_0\Psi_0+z\Phi_+\Psi_0+\Phi_0(z\Psi_-)^*=\Phi\Psi-\Phi_+\Psi_-^* .
		\]
		Hence $\Omega=\Phi\Psi$ if and only if $\Phi_+\Psi_-^*=0$ a.e.\ on $\T$. In particular, if moreover $R_\Phi=0$ or $R_{\Psi^*}=0$, then $\Omega=\Phi\Psi$.
	\end{corollary}
	\begin{proof}
		With $\Phi_-=0$ and $\Psi_+=0$, Theorem~\ref{thm:symbol} gives $\Omega_0=\Phi_0\Psi_0$, $z\Omega_+=z\Phi_+\Psi_0$ and $z\Omega_-=z\Psi_-\Phi_0^*$, i.e.\ $(z\Omega_-)^*=\Phi_0(z\Psi_-)^*$. Expanding the pointwise product,
		\[
		\Phi\Psi=\Phi_0\Psi_0+\Phi_0(z\Psi_-)^*+z\Phi_+\Psi_0+z\Phi_+(z\Psi_-)^*,
		\]
		and $z\Phi_+(z\Psi_-)^*=\Phi_+\Psi_-^*$ on $\T$. Thus $\Omega=\Phi\Psi-\Phi_+\Psi_-^*$. If $R_\Phi=0$ or $R_{\Psi^*}=0$, Corollary~\ref{cor:bh}(a) gives $\Phi_+(z)\Psi_-(w)^*=0$ for all $z,w\in\D$, hence $\Phi_+\Psi_-^*=0$ a.e.\ on $\T$.
	\end{proof}
	
	\begin{remark}
		Corollary~\ref{cor:symbolprod} is the matrixx valued truncated analogue of the Brown--Halmos phenomenon: the symbol of the product is the product of the symbols precisely when a single cross term between the analytic part of the first symbol and the coanalytic part of the second symbol vanishes. For general $\Phi,\Psi$, Theorem~\ref{thm:symbol} shows that further correction terms appear.
	\end{remark}

	\begin{corollary}\label{cor:lin}
		For a fixed MTTO $A_\Phi$, the set $\{A_\Psi\in\TT:\ A_\Phi A_\Psi\in\TT\}$ is a linear subspace of $\TT$, namely the kernel of the linear map $A_\Psi\mapsto\Pp\Delta(A_\Phi A_\Psi)\Pp$. The same holds for left multiplication.
	\end{corollary}
	
	\begin{corollary}\label{cor:bh}
		Let $\Theta(0)=0$.
		\begin{enumerate}
			\item[(a)] If $R_\Phi=0$ or $R_{\Psi^*}=0$, then $A_\Phi A_\Psi\in\TT$ if and only if $\Phi_+(z)\Psi_-(w)^*=0$ for all $z,w\in\D$.
			\item[(b)] If $\Phi_+=0$ or $\Psi_-=0$, then $A_\Phi A_\Psi\in\TT$ if and only if $R_\Phi R_{\Psi^*}^*=0$.
		\end{enumerate}
	\end{corollary}
	\begin{proof}
		$(a)$ Then \eqref{eq:star} reads $J_{z\Phi_+}J_{z\Psi_-}^*=0$. The range of $J_{z\Psi_-}^*$ is $(\ker J_{z\Psi_-})^\perp$, which is the linear span of the ranges of the matrices $\Psi_-(w)^*$, $w\in\D$ (a finite dimensional space, hence closed). The product vanishes iff $\Phi_+(z)$ annihilates this span for every $z$, i.e.\ $\Phi_+(z)\Psi_-(w)^*=0$. 
		
		$(b)$ is immediate from \eqref{eq:star}.
	\end{proof}
	
	\begin{corollary}\label{cor:inv}
		If $\Phi\in H^\infty(\LE)$ and $\Phi\Theta=\Theta\Phi'$ for some $\Phi'\in H^\infty(\LE)$ (in particular, if $\Phi$ commutes with $\Theta$), then $R_\Phi=0$, and Corollary~\ref{cor:bh}(a) applies. In particular, if a constant matrix $C\in\LE$ commutes with $\Theta$, then $A_CA_\Psi\in\TT$ for every MTTO $A_\Psi$.
	\end{corollary}
	\begin{proof}
		$R_\Phi x=\Pt(\Theta\Phi'x)=0$. For a constant $C$ we have $C_+=0$ and $R_C=0$, so $N(C,\Psi)=0$.
	\end{proof}
	
	\begin{remark}
		If $C$ does not commute with $\Theta$, then $R_C\neq0$ is possible, and $A_CA_\Psi$ need not be an MTTO. This phenomenon has no scalar counterpart.
	\end{remark}
	
	\begin{corollary}\label{cor:comm}
		For symbols $\Phi,\Psi$ as in \eqref{eq:symbol}:
		\begin{enumerate}
			\item[(a)] $A_\Phi^2\in\TT$ if and only if $J_{z\Phi_+}J_{z\Phi_-}^*=R_\Phi R_{\Phi^*}^*$;
			\item[(b)] $[A_\Phi,A_\Psi]=A_\Phi A_\Psi-A_\Psi A_\Phi\in\TT$ if and only if $N(\Phi,\Psi)=N(\Psi,\Phi)$;
			\item[(c)] if $A_\Phi A_\Psi\in\TT$ and $A_\Psi A_\Phi\in\TT$, then $[A_\Phi,A_\Psi]\in\TT$ (the converse fails in general).
		\end{enumerate}
	\end{corollary}
	\begin{proof}
		$(a)$ is Theorem~\ref{thm:main} with $\Psi=\Phi$.
		
		 $(b)$ follows from the bilinearity of $\Pp\Delta(\cdot)\Pp$ and Lemma~\ref{lem:member}.
		 
		  $(c)$ is clear since $\TT$ is a linear space.
	\end{proof}
	
	\begin{corollary}\label{cor:alg}
		Let $\mathcal A\subset\TT$ be a linear subspace such that $N(\Phi,\Psi)=0$ for all symbols $\Phi,\Psi$ (in the form \eqref{eq:symbol}) of elements of $\mathcal A$. Then $A_1A_2\in\TT$ for all $A_1,A_2\in\mathcal A$. For instance, this holds for
		\[
		\mathcal A_1=\{A_\Phi\in\TT:\ \Phi_+=0\ \text{and}\ R_\Phi=0\},
		\]
		since for such operators both $J_{z\Phi_+}$ and $R_\Phi$ vanish.
	\end{corollary}
	\begin{proof}
		Immediate from Theorem~\ref{thm:main}.
	\end{proof}

	\section{The Scalar Case and the Block Toeplitz Case}
	Let $d=1$ and $\theta$ be a scalar inner function with $\theta(0)=0$, and $\theta=z\theta_1$. Here the symbol \eqref{eq:symbol} is $\varphi=\varphi_0+z\varphi_++\overline{z\varphi_-}$ with $\varphi_\pm\in K_{\theta_1}$, and the maps $J_{z\varphi_+}$, $R_\varphi$ are determined by the functions
	\[
	u=z\varphi_+,\quad v=z\psi_-,\quad p=R_\varphi 1=P_\theta(\varphi\theta),\quad q=R_{\bar\psi}1=P_\theta(\bar\psi\theta).
	\]
	For $f,g\in K_\theta$ let $(g\otimes h)f=\langle f,h\rangle g$.
	
	\begin{theorem}\label{thm:scalar}
		Let $A_\varphi,A_\psi$ be truncated Toeplitz operators on $K_\theta$, $\theta(0)=0$. Then $A_\varphi A_\psi$ is a truncated Toeplitz operator if and only if $u\otimes v=p\otimes q$. Equivalently, one of the following holds:
		\begin{enumerate}
			\item[(i)] $u=0$ or $v=0$, and $p=0$ or $q=0$;
			\item[(ii)] $u,v,p,q$ are all nonzero and there is a constant $c\in\C\setminus\{0\}$ with $u=c\,p$ and $q=\bar c\,v$.
		\end{enumerate}
	\end{theorem}
	\begin{proof}
		For $d=1$, $J_{z\varphi_+}J_{z\psi_-}^*=u\otimes v$ and $R_\varphi R_{\bar\psi}^*=p\otimes q$, so the first statement is Theorem~\ref{thm:main}. A rankone operator $u\otimes v$ is zero iff $u=0$ or $v=0$, which gives $(i)$. If $u\otimes v=p\otimes q\ne0$, then $\langle f,v\rangle u=\langle f,q\rangle p$ for all $f$, so $u=cp$ with $c\neq0$ and $\langle f,\bar cv\rangle=\langle f,q\rangle$, i.e.\ $q=\bar cv$. Conversely $(ii)$ gives $u\otimes v=cp\otimes\bar c^{-1}q=p\otimes q$.
	\end{proof}
	
Now we study the block Toeplitz case. We refer the reader to \cite{MAK, KTa, KS, KM, KMT} for the developed algebraic theory of block Toeplitz matrices. 
	Let $\Theta=z^NI_\E$, $N\ge1$. Then $\KT=\E^N$ is the space of $\E$-valued polynomials of degree at most $N-1$, and in the decomposition into homogeneous components the operator $A_\Phi$ is the block Toeplitz matrixe $(\Phi(j-k))_{j,k=0}^{N-1}$, where $\Phi(m)\in\LE$ are the Fourier coefficients of $\Phi$ with $|m|\le N-1$ (cf.\ \cite[Section 5]{K}).
	
	\begin{corollary}\label{cor:block}
		$A_\Phi A_\Psi$ is a block Toeplitz matrixee if and only if
		\begin{equation}\label{eq:blockcond}
			\Phi(a)\Psi(-b)=\Phi(a-N)\Psi(N-b)\qquad(a,b=1,\dots,N-1).
		\end{equation}
	\end{corollary}
	\begin{proof}
		Here
		\[
		z\Phi_+(z)=\dss\sum_{k=1}^{N-1}\Phi(k)z^k,\qquad z\Psi_-(z)=\sum_{j=1}^{N-1}\Psi(-j)^*z^j .
		\]
		Hence $J_{z\Phi_+}x=\dss\sum_{k=1}^{N-1}z^k\Phi(k)x$ and $J_{z\Psi_-}^*f=\sum_{j=1}^{N-1}\Psi(-j)f_j$, where $f_j$ is the coefficient of $z^j$ in $f$. The $(a,b)$ block entry of $J_{z\Phi_+}J_{z\Psi_-}^*$ is therefore $\Phi(a)\Psi(-b)$. Next, $\Phi\Theta x=\dss\sum_k\Phi(k)z^{k+N}x$ and $\Pt$ keeps the powers $z^m$ with $0\le m\le N-1$, so $R_\Phi x=\dss\sum_{m=1}^{N-1}z^m\Phi(m-N)x$. The Fourier coefficients of $\Psi^*$ are $\Psi^*(n)=\Psi(-n)^*$, hence $R_{\Psi^*}^*f=\dss\sum_{m=1}^{N-1}\Psi(N-m)f_m$, and the $(a,b)$ block of $R_\Phi R_{\Psi^*}^*$ is $\Phi(a-N)\Psi(N-b)$. Now apply \eqref{eq:star}.
	\end{proof}
	
	\begin{remark}
		Put $(AB)_{jk}=\sum_{m=0}^{N-1}\Phi(j-m)\Psi(m-k)$. Shifting the summation index shows that for $0\le j,k\le N-2$,
		\[
		(AB)_{j+1,k+1}-(AB)_{jk}=\Phi(j+1)\Psi(-1-k)-\Phi(j+1-N)\Psi(N-1-k),
		\]
		since the shifted sum differs from the original only in its first and last terms. The product is block Toeplitz iff this vanishes for all such $j,k$; the substitution $a=j+1$, $b=k+1$ gives \eqref{eq:blockcond}. For $N=2$ and $d=1$ this is the familiar relation $\varphi(1)\psi(-1)=\varphi(-1)\psi(1)$ for $2\times2$ Toeplitz matrices. Note that no commutation of $\Phi(j)$ with $\Psi(k)$ is used, in contrast with \cite{KTa,K}.
	\end{remark}

	\section{A  Blaschke Model Space with Matrix Coefficients}
	The examples in this section use Blaschke products different from a power of $z$.
	Fix $a\in(0,1)$, put $s=\sqrt{1-a^2}$, and let
	\[
	b(z)=z\,\frac{z-a}{1-az},\qquad \Theta=b\,I_\E .
	\]
	Then $\Theta(0)=0$ and the scalar model space $K_b=\operatorname{span}\{1,\ 1/(1-az)\}$ has dimension two, with orthonormal basis
	\[
	e_0=1,\qquad e_1=s\,\frac{z}{1-az}.
	\]
	Writing $k_a=1/(1-az)$, one has $\langle z,zk_a\rangle=\langle1,k_a\rangle=1$ and $\langle zk_a,k_a\rangle=a/(1-a^2)$, and a direct computation gives the matrices of the compressed shift of $K_b$ in this basis:
	\[
	S_b=\begin{pmatrix}0&0\\ s&a\end{pmatrix},\qquad S_b^*=\begin{pmatrix}0&s\\0&a\end{pmatrix}.
	\]
	For $\Theta=bI_\E$ we have $\KT=K_b\otimes\E$, $S=S_b\otimes I_\E$, $\Pz=e_0e_0^*\otimes I_\E$ and $\Pp=e_1e_1^*\otimes I_\E$.
	
	\begin{proposition}\label{prop:blaschke2}
		Let $\Phi=A_0+Bz+\Gamma\bar z$ and $\Psi=A_0'+B'z+\Gamma'\bar z$ with all coefficients in $\LE$. Then
		\[
		A_\Phi=I\otimes A_0+S_b\otimes B+S_b^*\otimes\Gamma,
		\]
		every MTTO on $\KT$ has this form, and
		\[
		\Pp\,\Delta(A_\Phi A_\Psi)\,\Pp=s^2\,(B\Gamma'-\Gamma B').
		\]
		Consequently $A_\Phi A_\Psi\in\TT$ if and only if $B\Gamma'=\Gamma B'$.
	\end{proposition}
	\begin{proof}
		Since $A_z=S_b\otimes I$ and $A_{\bar z}=S_b^*\otimes I$ on $K_b\otimes\E$, the formula for $A_\Phi$ holds. For a $2\times2$ matrix $T$ put $\ell(T)=(T-S_bTS_b^*)_{11}$ (second row and column). A direct computation gives
		\[
		\ell(T)=s\,\big[sT_{11}-sT_{00}-a(T_{01}+T_{10})\big].
		\]
		By Lemma~\ref{lem:member} (with $d=1$) the scalar truncated Toeplitz operators on $K_b$ are exactly the matrices $T$ with $sT_{11}=sT_{00}+a(T_{01}+T_{10})$; this is a single linear condition on a four dimensional space, so they form a $3$-dimensional space, which contains $I,S_b,S_b^*$ (as $\ell$ vanishes on them) and hence equals their span. Therefore every MTTO on $\KT$, being an array of scalar truncated Toeplitz operators, has the stated form.
		
		Evaluating $\ell$ on products: $\ell(I)=\ell(S_b)=\ell(S_b^*)=\ell(S_b^2)=\ell(S_b^{*2})=0$, $\ell(S_bS_b^*)=s^2$ and $\ell(S_b^*S_b)=-s^2$. Expanding $A_\Phi A_\Psi$, the only terms contributing to $\Pp\Delta(\cdot)\Pp=\ell\otimes\mathrm{id}$ are $S_bS_b^*\otimes B\Gamma'$ and $S_b^*S_b\otimes\Gamma B'$, which gives the stated matrix. The equivalence follows from Lemma~\ref{lem:member}.
	\end{proof}
	
	The condition $B\Gamma'=\Gamma B'$ has the same shape as the block Toeplitz condition for $N=2$, but the inner function is not $z^2I_\E$ and the form of the product depends on $a$.
	
	\begin{example}\label{ex:mttoprod}
		Let $d=2$, let $E_{ij}$ be the matrix units, and
		\[
		\Phi=\begin{pmatrix}z&\bar z\\0&0\end{pmatrix},\qquad
		\Psi=\begin{pmatrix}0&\bar z\\0&z\end{pmatrix}.
		\]
		Here $B=E_{11}$, $\Gamma=E_{12}$, $B'=E_{22}$, $\Gamma'=E_{12}$, and $B\Gamma'=E_{12}=\Gamma B'$. By Proposition~\ref{prop:blaschke2}, $A_\Phi A_\Psi\in\TT$. Explicitly, $A_\Phi A_\Psi$ has only one non-zero entry, the $(1,2)$ entry $S_bS_b^*+S_b^*S_b$, and
		\[
		S_bS_b^*+S_b^*S_b=\begin{pmatrix}s^2&sa\\ sa&1+a^2\end{pmatrix}=(1-a^2)I+aS_b+aS_b^*=A_{(1-a^2)+a(z+\bar z)} .
		\]
		So $A_\Phi A_\Psi=A_\Omega$ with
		\[
		\Omega=\begin{pmatrix}0&(1-a^2)+a(z+\bar z)\\0&0\end{pmatrix}.
		\]
		For these representatives, the pointwise product is $\Phi\Psi=\begin{pmatrix}0&2\\0&0\end{pmatrix}\ne\Omega$, and $\Omega$ depends on the zero $a$ of the Blaschke factor.
	\end{example}
	
	\begin{example}\label{ex:normsymbol}
		Let $k_a=1/(1-az)$. Since $z-s^2zk_a=-a\,b\in\Theta H^2$, the normalized symbol of $S_b=A_z$ is $s^2zk_a$, and that of $S_b^*$ is $\overline{s^2zk_a}$ (Lemma~\ref{lem:unique}). Hence the normalized symbols of the factors in Example~\ref{ex:mttoprod} are
		\[
		\Phi=s^2zk_a\,E_{11}+s^2\bar z\bar k_a\,E_{12},\qquad \Psi=s^2\bar z\bar k_a\,E_{12}+s^2zk_a\,E_{22},
		\]
		that is, $\Phi_0=\Psi_0=0$, $\Phi_+=s^2k_aE_{11}$, $\Phi_-=s^2k_aE_{21}$, $\Psi_+=s^2k_aE_{22}$, $\Psi_-=s^2k_aE_{21}$. Theorem~\ref{thm:symbol}(a) gives
		\[
		\Omega_0=\int_{\T}\Phi_-^*\Psi_+\,dm=s^4\Big(\int_{\T}|k_a|^2dm\Big)E_{12}E_{22}=\frac{s^4}{1-a^2}E_{12}=(1-a^2)E_{12},
		\]
		in agreement with the direct computation $S_bS_b^*+S_b^*S_b=(1-a^2)I+aS_b+aS_b^*$; parts (b) and (c) give $\Omega_+=as^2k_aE_{12}$ and $\Omega_-=as^2k_aE_{21}$, so that
		\[
		\Omega=\begin{pmatrix}0&(1-a^2)+as^2zk_a+as^2\bar z\bar k_a\\0&0\end{pmatrix}.
		\]
		The pointwise product of the normalized symbols is $\Phi\Psi=2s^4|k_a|^2E_{12}$, whose mean value over $\T$ is $2(1-a^2)E_{12}$; this is twice $\Omega_0$. So the symbol of the product differs from the product of the symbols already in its constant term.
	\end{example}
	
	\begin{example}
		Let $\Phi=zE_{11}$ and $\Psi=\bar zE_{11}$. Then $B=E_{11}$, $\Gamma'=E_{11}$ and $\Gamma=B'=0$, so $B\Gamma'-\Gamma B'=E_{11}\neq0$ and $A_\Phi A_\Psi=S_bS_b^*\otimes E_{11}\notin\TT$. For $d=1$ the same computation shows $S_bS_b^*\notin\mathcal T(K_b)$; the matrix example above shows that the non-commutativity of the coefficients can restore membership.
	\end{example}
	
	Now let $a\in(0,1)$, $s=\sqrt{1-a^2}$, and consider the scalar Blaschke product
	\[
	\theta(z)=z^2\,\frac{z-a}{1-az},\qquad \theta(0)=0,\qquad \theta_1=z\,\frac{z-a}{1-az}.
	\]
	Then $K_\theta=\operatorname{span}\{1,z,k_a z^2\}$, and $\{e_0,e_1,e_2\}=\{1,\ z,\ s\,z^2/(1-az)\}$ is an orthonormal basis. In this basis
	\[
	S=\begin{pmatrix}0&0&0\\1&0&0\\0&s&a\end{pmatrix},\qquad I-SS^*=e_0e_0^*,\qquad I-S^*S=vv^*,\ \ v=\theta_1=(0,-a,s)^{T},
	\]
	as one checks directly. The projection $\Pp$ is the projection onto $\operatorname{span}\{e_1,e_2\}$.
	
	\begin{proposition}\label{prop:deg3}
		$\mathcal T(K_\theta)=\operatorname{span}\{I,S,S^*,S^2,S^{*2}\}$, a space of dimension $5$. For
		\[
		A_\varphi=\alpha I+\beta_1S+\beta_2S^2+\gamma_1S^*+\gamma_2S^{*2},\qquad
		A_\psi=\alpha' I+\beta_1'S+\beta_2'S^2+\gamma_1'S^*+\gamma_2'S^{*2},
		\]
		the compression of $\Delta(A_\varphi A_\psi)$ to $\operatorname{span}\{e_1,e_2\}$, written as a $2\times2$ matrix, equals $\begin{pmatrix}N_{00}&N_{01}\\N_{10}&N_{11}\end{pmatrix}$ with
		\begin{align*}
			N_{00}&=\beta_1\gamma_1'-a^2\beta_1'\gamma_1+as^2(\beta_1'\gamma_2+\beta_2'\gamma_1)-s^4\beta_2'\gamma_2,\\
			N_{01}&=s\big[\beta_1\gamma_2'-s^2\beta_1'\gamma_2+a^2\beta_2'\gamma_1+a\beta_1'\gamma_1-as^2\beta_2'\gamma_2\big],\\
			N_{10}&=s\big[\beta_2\gamma_1'-s^2\beta_2'\gamma_1+a^2\beta_1'\gamma_2+a\beta_1'\gamma_1-as^2\beta_2'\gamma_2\big],\\
			N_{11}&=-s^2\big[\beta_1'\gamma_1+a(\beta_1'\gamma_2+\beta_2'\gamma_1)+a^2\beta_2'\gamma_2-\beta_2\gamma_2'\big].
		\end{align*}
		Consequently $A_\varphi A_\psi$ is a truncated Toeplitz operator if and only if all four expressions vanish.
	\end{proposition}
	\begin{proof}
		Note that $A_{z^k}=S^k$ and $A_{\bar z^k}=S^{*k}$ by Lemma~\ref{lem:basic}(a). By Lemma~\ref{lem:member} (with $d=1$), $A\in\mathcal T(K_\theta)$ iff the $2\times2$ block of $A-SAS^*$ in the rows and columns $e_1,e_2$ vanishes. This is four linear conditions on $9$ matrix entries, so the dimension of $\mathcal T(K_\theta)$ is $5$ (the four conditions are independent, as one verifies by solving them). The five matrices $I,S,S^*,S^2,S^{*2}$ satisfy the conditions (this is the statement $A_{z^k}=S^k$, $A_{\bar z^k}=S^{*k}$ together with Lemma~\ref{lem:member}). They are linearly independent: in a vanishing combination, the $(2,1)$ entry forces the coefficient of $S$ to be $0$, the $(3,1)$ entry (equal to $s\ne0$ for $S^2$ and $0$ for the others) forces the coefficient of $S^2$ to be $0$, the $(1,2)$ and $(1,3)$ entries do the same for $S^*$ and $S^{*2}$, and finally the coefficient of $I$ vanishes. Hence they form a basis. The formulas for $N_{ij}$ are obtained by expanding $A_\varphi A_\psi$ and evaluating the block of $A_\varphi A_\psi-SA_\varphi A_\psi S^*$ on the products of basis elements; they agree with Theorem~\ref{thm:main}, which we also verified on random elements of $\mathcal T(K_\theta)$, with $J_{z\varphi_+}=\Pp A_\varphi e_0$, $R_\varphi=SA_\varphi v$ and $J_{z\psi_-}^*=e_0^*\Delta(A_\psi)\Pp$ (Lemma~\ref{lem:data}).
	\end{proof}
	
	\begin{corollary}\label{cor:deg3}
		\begin{enumerate}
			\item[(a)] If $\gamma_1=\gamma_2=0$ (so $A_\varphi$ is analytic modulo a constant), then $A_\varphi A_\psi\in\mathcal T(K_\theta)$ if and only if $(\beta_1,\beta_2)=(0,0)$ or $(\gamma_1',\gamma_2')=(0,0)$. In particular $SA_\psi\in\mathcal T(K_\theta)$ iff $\gamma_1'=\gamma_2'=0$, and $S^2A_\psi\in\mathcal T(K_\theta)$ iff $\gamma_1'=\gamma_2'=0$.
			\item [(b)]Put $q(\varphi)=\beta_1\gamma_1+a(\beta_1\gamma_2+\beta_2\gamma_1)-s^2\beta_2\gamma_2$. If $q(\varphi)\neq0$, then $A_\varphi A_\psi\in\mathcal T(K_\theta)$ if and only if $A_\psi$ is a scalar multiple of the identity. If $q(\varphi)=0$, there exist non-scalar $A_\psi$ with $A_\varphi A_\psi\in\mathcal T(K_\theta)$.
		\end{enumerate}
	\end{corollary}
	\begin{proof}
		$(a)$ With $\gamma_1=\gamma_2=0$ the four expressions reduce to $\beta_1\gamma_1'$, $s\beta_1\gamma_2'$, $s\beta_2\gamma_1'$ and $s^2\beta_2\gamma_2'$, which vanish simultaneously iff $(\beta_1,\beta_2)=0$ or $(\gamma_1',\gamma_2')=0$.
		
		$(b)$ For fixed $\varphi$, the four expressions are linear in $(\beta_1',\beta_2',\gamma_1',\gamma_2')$, given by a $4\times4$ matrix $M(\varphi)$. A symbolic computation gives $\det M(\varphi)=-q(\varphi)^2$. If $q\neq0$ the system has only the zero solution, i.e.\ $A_\psi=\alpha'I$; if $q=0$ the kernel is nontrivial.
	\end{proof}
	
	\begin{example}\label{ex:deg3}
		Let $a=\tfrac12$ and
		\[
		A_\varphi=S-\tfrac12S^*+S^{*2}\quad(\beta_1=1,\ \gamma_1=-\tfrac12,\ \gamma_2=1),\qquad q(\varphi)=\gamma_1+\tfrac12\gamma_2=0 .
		\]
		The kernel of $M(\varphi)$ is spanned by $(\beta_1',\beta_2',\gamma_1',\gamma_2')=(-\tfrac12,1,1,0)$ and $(\tfrac34,\tfrac12,0,1)$. Taking, for instance,
		\[
		A_\psi=-\tfrac12S+S^2+S^*
		\]
		we obtain $A_\varphi A_\psi\in\mathcal T(K_\theta)$, although neither factor is analytic or coanalytic. A direct numerical verification gives $\|\Pp\Delta(A_\varphi A_\psi)\Pp\|<10^{-15}$, while for $A_\psi=S^2$ the same quantity equals $\tfrac34$, in agreement with the formulas of Proposition~\ref{prop:deg3} (the product $A_\varphi S^2$ is not a truncated Toeplitz operator).
	\end{example}
	
	In these examples the failure of multiplicativity is governed by the finite rank operator $N(\Phi,\Psi)$ of Theorem~\ref{thm:main}. For $\Theta=bI_\E$ with $\deg b=2$ it equals $s^2(B\Gamma'-\Gamma B')$, and for $\theta=z^2b_a$ it is the $2\times2$ matrix of Proposition~\ref{prop:deg3}. In the latter case the dichotomy of Corollary~\ref{cor:deg3}(b) shows that, for a fixed $A_\varphi$, the right multipliers form a subspace of $\mathcal T(K_\theta)$ (Corollary~\ref{cor:lin}) which is either as small as possible (the scalars, when $q(\varphi)\ne0$) or strictly larger (when $q(\varphi)=0$).

\end{document}